\documentclass[twocolumn]{autart}
\usepackage{graphicx}      
\usepackage{natbib}        
\usepackage{amsmath,amsfonts,amssymb}
\usepackage{mathrsfs}
\usepackage[usenames]{color}
\usepackage{float}

\newcommand{\mh}{\mathfrak{h}}

\newcommand{\R}{\mathbb{R}}
\newcommand{\C}{\mathbb{C}}

\newcommand{\<}{\leqslant}
\renewcommand{\>}{\geqslant}

\newcommand{\Sum}{\sum\limits}
\renewcommand{\vec}{\mathrm{vec}}

\renewcommand{\Re}{\textup{Re}}
\renewcommand{\Im}{\textup{Im}}

\newcommand{\ph}{\varphi}
\newcommand{\dd}{\mathrm{d}}
\newcommand{\dt}{\mathrm{d}t}
\newcommand{\eqd}{\stackrel{\textup{def}}{=}}

\newtheorem{assumption}{Assumption}
\begin{document}
\begin{frontmatter}

\title{Delay Lyapunov Matrix and the Exponential Test Functions Framework\thanksref{footnoteinfo}} 

\thanks[footnoteinfo]{The material in this paper was partially presented at the 19th IFAC Workshop on Time Delay Systems, Gif-sur-Yvette, France, Jun 30 -- Jul 02, 2025, see \cite{My_exponential}. Funded by the German Science Foundation (DFG, Deutsche Forschungsgemeinschaft) -- project number 552846308.}

\author[First]{Irina V. Aleksandrova}\ead{aleksandrova@iam.uni-bonn.de}

\address[First]{University of Bonn, Institute for Applied Mathematics, Endenicher Allee 60, D-53115, Bonn, Germany}  


\begin{abstract}                          
In this work, we propose a new exponential test functions framework in the context of the delay Lyapunov matrix-based stability tests for linear time-invariant retarded-type systems with multiple delays. First, we derive new stability criteria in terms of the delay Lyapunov matrix that require verifying the positive definiteness of a finite set of matrices whose dimension matches the system dimension. Second, our framework reveals an interesting connection between the values of the functionals with prescribed derivatives and the Laplace transform of the delay Lyapunov matrix. Some Laplace-domain properties of the delay Lyapunov matrix are discussed as well.
\end{abstract}

\end{frontmatter}


\section{Introduction}
In this work, we study the exponential stability of linear multiple delay systems of the form 
\begin{equation}
\label{sys_mult}
\dot{x}(t)=\sum_{j=0}^m A_j x(t-h_j),\quad t\>0,
\end{equation}
where $A_j\in\R^{n\times n}$ are constant matrices, and $0=h_0<h_1<\ldots<h_m=H$ are constant delays.
It is well-known that stability of LTI time delay systems can be characterized either in terms of their spectra or by means of Lyapunov--Krasovskii functionals \citep{HaleVerduyn}. While the first characterization demonstrates that the exponential stability of system~\textup{(\ref{sys_mult})} is equivalent to the condition 
$\Re(s)<0$ for any $s\in\Sigma_{(1)},$ where
\begin{align*}
\Sigma_{(1)} &= \Bigl\{s\in\C\;\Bigl|\; \det \Lambda (s)=0\Bigr\},
\end{align*}
\begin{align*}
\Lambda(s) &= sI - \sum_{k=0}^m e^{-sh_k} A_k, \notag
\end{align*}
the second 
requires a positive definite functional with a negative definite derivative along the solutions to establish stability \citep{Kras}. Two main strategies for selecting a suitable functional are to prescribe either a sufficiently general structure of the functional itself or its derivative. While the former approach leads to sufficient stability conditions in the form of LMIs \citep[][etc.]{Peet2009,Fridman_book,Seuret2015}, the advantage of the latter is that the functional is tailored to a particular system, yielding a necessary and sufficient characterization of exponential stability through the properties of 
the delay Lyapunov matrix \citep{KharZhab, Khar_book}. Important early contributions to the theory of functionals with prescribed derivatives include \cite{Repin, Infante, Datko1980}. This theory originated from the problem of determining a functional $v_0\!:\mathcal{C}_{[-H,0]}\to\R$
such that, along the solutions of system~(\ref{sys_mult}), the following equality holds: 
\begin{equation}
\label{eq_func_der}
\dfrac{\dd v_0(x_t)}{\dt} = -x^*(t) W x(t),\quad t\>0,
\end{equation}
where $W\in\R^{n\times n}$ is a given positive definite matrix. Although more general derivative conditions have been studied as well \citep{Repin, Infante, KharZhab}, leading in particular to complete-type functionals that are useful in many problems, it suffices to consider derivative~(\ref{eq_func_der}) for the purposes of this work. As shown in \cite{Huang}, the functional $v_0$ solving equation (\ref{eq_func_der}) is given by
\begin{equation}
\label{func}
v_0(\ph)=V(\ph,\ph),
\end{equation}
where $V$ is the bilinear functional,
\begin{align}
V&(\ph,\psi) =\varphi^*(0)\notag\\  &\times\Biggl[U(0)\psi(0)+\sum_{k=1}^m\int_{-h_k}^0 U^T(h_k+\theta)  A_k\psi(\theta)\dd\theta\Biggr]\notag\\
&+\sum_{j=1}^m\int_{-h_j}^0 \varphi^*(\theta_1) A_j^T \Biggl[U(h_j+\theta_1)\psi(0) \label{func_bilinear}
\\
&+\sum_{k=1}^m \int_{-h_k}^0 U(\theta_1+h_j-\theta_2-h_k)\notag
A_k\psi(\theta_2)\dd\theta_2 \Biggr]\dd\theta_1,
\end{align}
and $U$ is the \textit{delay Lyapunov matrix} defined as follows.
\begin{defn} \textup{\citep{Khar_book}}
\label{def_Lyapunov_matrix}
Given $W\in\R^{n\times n},$ a matrix function $U\in\mathcal C(\R,\R^{n\times n})$ is called the \textit{delay Lyapunov matrix} of system~\textup{(\ref{sys_mult})}, if it satisfies:

$\quad 1.$ The dynamic property:
\begin{align}
\label{eq_dynamic}
\dfrac{\dd U(\theta)}{\dd\theta} &= \sum_{j=0}^m U(\theta-h_j) A_j,\quad \theta>0,
\end{align}
$\quad 2.$ The symmetry property:
\begin{align*}
    U(-\theta) &= U^T(\theta),\quad\theta\in\R,
\end{align*}
$\quad 3.$ The algebraic property:
\begin{align}
    \label{eq_algebraic}
\Sum_{j=0}^m \Bigl(U^T(h_j) A_j + A_j^T U(h_j) \Bigr)=-W.
\end{align}
\end{defn}
The delay Lyapunov matrix has found interesting applications in control theory \citep{H2norm,Gomez2025} and in determining critical parameters for delay systems \citep{CritDel}. It has been recently revealed in \cite{Egorov2026} that this matrix can also be defined through the analytic continuation of a complex-valued matrix function. However, 
a remarkable property of the delay Lyapunov matrix which motivates this work is that, being a precise analogue of the solution to the algebraic Lyapunov equation for finite-dimensional systems, it captures all the information needed to characterize the stability of system~(\ref{sys_mult}).
More precisely, system~(\ref{sys_mult}) is exponentially stable, if and only if the delay Lyapunov matrix exists, and the following block matrices are positive definite for any $N\in\mathbb{N}\!:$
\begin{equation}
\label{matrix_U_block}
\mathcal K_N = \left\{U\left(\dfrac{(k-j)H}{N}\right)\right\}_{j,k=0}^{N}>0,
\end{equation}
see \cite{EgMond2014,Egorov2014}. Moreover, condition~(\ref{matrix_U_block}) becomes sufficient for stability already for $N=N^\star<\infty,$ where the value $N^\star$ can be computed explicitly from the system parameters \citep{Gomez2019,Mondie_review}, which is referred to as \emph{finite stability criteria} in terms of delay Lyapunov matrices.

Although conditions of the form~(\ref{matrix_U_block}) seem to be the most natural delay Lyapunov matrix-based stability conditions, their drawback is that the parameter $N^\star$ is often too large in practice, making the numerical verification of the condition $\mathcal K_{N^\star}>0$ impractical. This motivated a number of studies aimed at reducing the parameter $N^\star,$ unfortunately this was achieved at the expense of substantially increasing the complexity of the block matrix \citep[][]{Bajodek2021,Alexandrova2023,Portilla2026}.
The only studies where a considerable reduction of $N^\star$ has been achieved while preserving the structure of the stability test are \cite{Discr2025,Aleksandrova_Belov_SCL}, where the discretized Lyapunov functional method \citep{Gu_book} has been employed in a new context. However, this improvement remains limited by the quality of the piecewise-linear approximation underlying the discretized Lyapunov functional method.

Continuing our work in \cite{My_exponential}, we explore a fundamentally different approach in this paper. In contrast to previous approaches, which relied on various approximation schemes for either the kernels or the argument of the functional, the idea we exploit here, based on the theoretical foundation developed in \cite{My_Automatica2015,My_Automatica_neutral}, is to test the positive definiteness of the functional $v_0$ over a class of complex-valued exponential test functions rather than over arbitrary functions. As a result, we obtain new stability criteria requiring the verification of the positive definiteness of an $n\times n$ matrix depending on a complex parameter. The resulting criteria are finite-dimensional, since they only need to be verified over a finite grid defined within a bounded region of the complex plane. Interesting properties linking this exponential test functions framework to the Laplace-domain properties of the delay Lyapunov matrix are derived and discussed along the way. We emphasize that, although complex-valued initial functions and solutions are considered in this work, 
the values of both functional $v_0$ and its derivative along the solutions are real.


\textbf{Notation.} Given a continuous initial function with the values in $\C^n,$ $\ph\in\mathcal{C}_{[-H,0]}\eqd\mathcal{C}([-H,0],\C^n),$ the corresponding solution is denoted by $x(t,\ph),$ i.e., by definition $x(\theta,\ph)=\ph(\theta)$ for $\theta\in[-H,0].$ The space of continuous functions is equipped with the uniform norm $\|\ph\|_H=\max_{\theta\in[-H,0]}\|\ph(\theta)\|,$ where $\|\cdot\|$ is the Euclidean norm. The state of a time delay system~(\ref{sys_mult}) is a function defined by $x_t\!:\,\theta\to x(t+\theta),$ $ \theta\in [-H,0].$
For a matrix $X,$ $X>0$ means ``$X$ is positive definite''; 
$\otimes$ stands for the Kronecker matrix product; $\textup{vec}$ and $\textup{vec}^{-1}$ denote the column vectorization operation and its inverse, respectively;
$i=\sqrt{-1}.$ Given $z\in\mathbb{C}^n,$ $z^*\eqd\bar{z}^T,$ where bar denotes the complex conjugation. The unit sphere over $\C^n$ is denoted by
$\Gamma_1 = \bigl\{\gamma\in\C^n\bigl|\;\|\gamma\|=1\bigr\}.$

\section{Preliminaries}



Several important theoretical preliminaries are given in this section. First, 
the delay Lyapunov matrix exists and is unique for any given $W,$ if and only if the so-called \emph{Lyapunov condition} holds, i.e. system~\eqref{sys_mult} does not simultaneously admit eigenvalues $s_0$ and $-s_0$ \citep{Khar_book}. This motivates the following assumption, which is made throughout this work:

\begin{assumption}
\label{assump_1}
    The Lyapunov condition holds.
\end{assumption}

For single-delay systems, the Lyapunov condition can be readily verified in practice \citep[][Theorem~2.10, p.~57]{Khar_book}. A similar idea is applicable for multiple commensurate delay systems, see Section~\ref{sec_LM_computation} for details.
Next, given the set of functions
$$
\mathcal{S} = \Bigl\{\ph\in\mathcal{C}_{[-H,0]}\;\Bigl|\; \|\ph(0)\|=\|\ph\|_H\Bigr\}, 
$$
the following result provides the theoretical foundation for our work.
\begin{thm} \textup{\citep{My_Automatica2015,My_Automatica_neutral}}
    \label{thm_preliminaries}
    Let Assumption~\textup{\ref{assump_1}} hold.
    Then, system~\textup{(\ref{sys_mult})} is exponentially stable, if and only if
    \begin{gather*}
\exists\,\alpha_0>0:\quad v_0(\ph)>\alpha_0\|\ph(0)\|^2\quad\forall\,\ph\in \mathcal{S}.
    \end{gather*}
    Moreover, if system~\textup{(\ref{sys_mult})} is unstable then there exists a function $\widetilde{\ph}\in\mathcal{S}$ and $\beta_0>0$ such that 
     \begin{gather*}
v_0(\widetilde{\ph})\<-\beta_0\|\widetilde{\ph}(0)\|^2.
    \end{gather*}
\end{thm}
Both constants $\alpha_0$ and $\beta_0$ can be calculated explicitly, see Section~\ref{sec_implementation} for details.

\section{Exponential test functions framework}

\subsection{Motivation}
\label{sec_motivation}

In this section, we describe the core idea of the exponential test functions framework.
Clearly, the Lyapunov condition excludes the eigenvalues on the imaginary axis. Hence, the instability of system~(\ref{sys_mult}) implies that there exists $s\in\Sigma_{(1)}$ with $\Re(s)>0,$ which lies, moreover, in a bounded domain of the complex plane. That is, 
if system~(\ref{sys_mult}) is unstable then there exists $s\in \Sigma_{(1)}\cap \mathcal D,$ where
$$
\mathcal D=\Bigl\{ s\in\C \;\Bigl|\; 0<\Re(s)\<\hat{\alpha},\; 0\<\Im(s)\<\hat{\beta}\Bigr\}.
$$
The possible ways to define the constants $\hat{\alpha}$ and $\hat{\beta}$ are discussed later in Section~\ref{sec_implementation}. 
The key observation underlying this work is that the function
$\widetilde{\ph}\in\mathcal{S}$ in the instability part of Theorem~\ref{thm_preliminaries} is nothing else but an initial function corresponding to the unstable solution, namely,
\begin{equation}
\label{function_ph_s}
\widetilde{\ph}(\theta)=e^{s\theta}\gamma, \quad \theta\in[-H,0], 
\end{equation}
where $s\in \Sigma_{(1)}\cap\, \mathcal D$ and $\gamma\in\Gamma_1,$ which obviously belongs to $\mathcal S.$ It follows that the set $\mathcal{S}$ in  Theorem~\ref{thm_preliminaries} can be replaced with the class of exponential test functions of the form~(\ref{function_ph_s}), where $s$ is any complex number in $\mathcal D.$ In the sequel, a member of this class is denoted by
$$e^{s\cdot}\gamma\!:\quad\theta\to e^{s\theta}\gamma,\quad\theta\in[-H,0].$$
We conclude that the positivity of the functional $v_0$ can be verified on the above class of functions only:
\begin{thm}
\label{thm_1}
Let Assumption~\textup{\ref{assump_1}} hold.
System~\textup{(\ref{sys_mult})} is exponentially stable, if and only if
%
$$v_0(e^{s\cdot}\gamma)>0\quad \forall\,s\in\mathcal D,\quad \forall\,\gamma\in\Gamma_1.$$
\end{thm}



\subsection{The value of $v_0$ on exponential test functions}
It turns out that the value of the functional $v_0$ in Theorem~\ref{thm_1} 
can be calculated explicitly. To do this,
we first introduce the following integral terms:
\begin{align}
\label{integral_terms_L_k}
\mathcal{L}_k(s) &= \int_{0}^{h_k} e^{s\theta} U(\theta) \dd\theta,
\\
\mathcal{F}_{kj}(s) &= \int_{0}^{h_k} e^{s\theta} U(\theta-h_j) \dd \theta,\quad k,j=\overline{1,m}.\notag
\end{align}
One gets an obvious relation between these terms
multiplying the dynamic property~(\ref{eq_dynamic}) by $e^{s\theta}$ and integrating it over $[0,h_k]:$
\begin{gather}
\label{aux_relation_integrals}
\Sum_{j=1}^m \mathcal{F}_{kj}(s) A_j = e^{s h_k} U(h_k) -  U(0) - \mathcal L_k(s) (s I + A_0).
\end{gather}
The proof of the following result is given in Appendix~\ref{app_1}.
\begin{thm}
\label{thm_value_bilinear}
Given $\gamma_1,\gamma_2\in\C^n$ and $s_1,s_2\in\C$ such that $\bar{s}_1 + s_2\ne 0,$ the value of the bilinear functional is given by
\begin{align}
\label{value_bilinear_func}
V(e^{s_1\cdot}\gamma_1,e^{s_2\cdot}\gamma_2) &= \dfrac{1}{\bar{s}_1 + s_2} \gamma_1^* Q(s_1,s_2)\gamma_2,
\end{align}
where
\begin{align}
Q(s_1,s_2) &= \Lambda^*(s_1) G(s_2) + G^*(s_1) \Lambda(s_2) - W, \notag\\
G(s) &=  U(0) + \Sum_{k=1}^m \mathcal{L}_k^T(s)\Bigl( A_k e^{-s h_k}\Bigr).\label{matrix_G_s} 
\end{align}
\end{thm}

\begin{cor}
\label{cor_value_functional}
    If $\Re(s)\ne 0$ then the value of functional~\textup{(\ref{func})} on an exponential test function is given by 
\begin{align}
\label{func_value_exp}
v_0(e^{s\cdot}\gamma) &= V(e^{s\cdot}\gamma,e^{s\cdot}\gamma) = \dfrac{1}{2\Re(s)} \gamma^* \mathcal K(s) \gamma,\\
\mathcal K(s) &=\Lambda^*(s) G(s) + G^*(s) \Lambda(s)-W.\notag
\end{align}
\end{cor}
\begin{rem}
The matrix $\mathcal K(s)$ in~\textup{(\ref{func_value_exp})} no longer involves double integrals. 
\end{rem}

\begin{cor}
\label{cor_func_on_sol}
If $s$ is an eigenvalue of the system with $\Re(s)\ne 0$ and $\gamma$ is the corresponding eigenvector then
$$
v_0(e^{s\cdot}\gamma) = - \dfrac{1}{2\Re(s)} \gamma^* W \gamma. 
$$
\end{cor}
\textit{Proof.} Indeed, $\Lambda(s)\gamma=0,$ 
if $s$ and $\gamma$ are an eigenvalue and eigenvector, respectively. $\hfill\Box$


\begin{rem}
    The statement of Corollary~\textup{\ref{cor_func_on_sol}} can be obtained directly by integrating equation~\textup{(\ref{eq_func_der})} along the solution $x(t,e^{s\cdot}\gamma)=e^{s t}\gamma$ generated by an exponential initial function. Indeed, in the case of exponential stability, i.e., $\Re(s)<0,$ one has for all solutions of this form:
\begin{align*}
v_0(e^{s\cdot}\gamma) &= \int_0^{+\infty} x^*(t,e^{s\cdot}\gamma) W x(t,e^{s\cdot}\gamma) \dt \\ &= \int_0^{+\infty} e^{2\Re(s)t}\dt\, \gamma^* W \gamma = - \dfrac{1}{2\Re(s)} \gamma^* W \gamma.
\end{align*}
If $\Re(s)>0$ then the integration of equation~\textup{(\ref{eq_func_der})} from $-\infty$ to $0$ gives the same result.
\end{rem}

%

\section{Finite Stability Test} 
\label{sec_stability_test}
Combining the results of Theorem~\ref{thm_1} and Corollary~\ref{cor_value_functional}, we conclude that the exponential stability of system~(\ref{sys_mult}) is equivalent to the condition
$$
\mathcal K(s)>0\quad \forall\,s\in\mathcal D.
$$
However, the set $\mathcal D$ is infinite. The aim of this section is to construct a grid over $\mathcal D$ such that verifying the above condition on the grid is sufficient to conclude on the stability, thus making the stability test finite. 

\subsection{Error Bound}
We start with the following error bound.
\begin{thm}
\label{thm_error}
    Given two exponential test functions $e^{s_1\cdot}\gamma,\,e^{s_2\cdot}\gamma$ with $\gamma\in\Gamma_1$ and $\Re(s_1),\,\Re(s_2)>0,$ the following bound holds:
    $$
\Bigl|v_0(e^{s_1\cdot}\gamma) - v_0(e^{s_2\cdot}\gamma)\Bigr|\< K |s_1-s_2|,
    $$
    where
\begin{align*}
&K = U_{\textup{max}} \left(1+\sum_{k=1}^m \|A_k\| h_k \right)\left(\sum_{k=1}^m \|A_k\| h_k^2 \right),\\ &U_{\textup{max}} =\max_{\theta\in[0,h]}\|U(\theta)\|.
\end{align*}
\end{thm}

\textit{Proof}. Substituting the exponential test functions in the functional~(\ref{func}) and bounding the norms, one gets straightforwardly
\begin{align*}
&\Bigl|v_0(e^{s_1\cdot}\gamma) - v_0(e^{s_2\cdot}\gamma)\Bigr| \< 2 U_{\textup{max}} \sum_{k=1}^m \|A_k\|\\ &\times \int_{-h_k}^0 \Bigl| e^{s_1\theta} - e^{s_2\theta}\Bigr|\dd\theta +U_{\textup{max}}\sum_{j=1}^m\sum_{k=1}^m \|A_j\|\|A_k\|\\ &\times \int_{-h_j}^0 \int_{-h_k}^0\Bigl| e^{\bar{s}_1\theta_1}e^{s_1\theta_2} - e^{\bar{s}_2\theta_1}e^{s_2\theta_2}\Bigr|\dd\theta_2\dd\theta_1.
\end{align*}
To bound the difference of exponentials in the first integral, we use the standard technique and consider an auxiliary function
$$
g(t) = e^{[ts_1+(1-t)s_2]\theta},\quad t\in[0,1],
$$
where $\theta\in[-h_k,0].$
Then, by the Fundamental Theorem of Calculus, we get
\begin{align*}
e^{s_1\theta} - e^{s_2\theta} &= g(1)-g(0) = \int_0^1 g'(t)\dd t\\ &= \theta(s_1-s_2)\int_0^1 e^{[ts_1+(1-t)s_2]\theta}\dd t.
\end{align*}
Since $\Re(s_1),\,\Re(s_2)>0$ and $\theta\<0,$ we arrive at the bound
\begin{align*}
\int_{-h_k}^0\Bigl| e^{s_1\theta} - e^{s_2\theta}\Bigr| \dd\theta \< |s_1-s_2| \int_{-h_k}^0 \!\!\!|\theta|\dd\theta = \dfrac{h_k^2 }{2} |s_1-s_2|.
\end{align*}
For the double integral term, one writes similarly
\begin{align*}
&\int_{-h_j}^0 \int_{-h_k}^0\Bigl| e^{\bar{s}_1\theta_1}e^{s_1\theta_2} - e^{\bar{s}_2\theta_1}e^{s_2\theta_2}\Bigr|\dd\theta_2\dd\theta_1\\
&\<\int_{-h_j}^0\Bigl| e^{\bar{s}_1\theta_1}\Bigr|\dd\theta_1\int_{-h_k}^0\Bigl|e^{s_1\theta_2} - e^{s_2\theta_2} \Bigr|\dd\theta_2 \\
&+\int_{-h_k}^0\Bigl| e^{s_2\theta_2}\Bigr|\dd\theta_2\int_{-h_j}^0\Bigl|e^{\bar{s}_1\theta_1} - e^{\bar{s}_2\theta_1} \Bigr|\dd\theta_1\\
&\< \dfrac12 \Bigl(h_j h_k^2+h_k h_j^2\Bigr)|s_1-s_2|.
\end{align*}
Gathering all terms, we get the desired bound. $\hfill\Box$

\subsection{Stability Criteria}
Assume that $\mathcal D_\delta\subset\C_{\Re>0}$ is a finite 
grid over $\mathcal D$ chosen in such a way that the following property holds:
\begin{equation}
\label{grid_property}
\forall\,s\in \mathcal D\quad\exists \, s_1\in \mathcal D_\delta:\quad |s-s_1|\<\delta,
\end{equation}
see Section~\ref{sec_implementation} for details.
We now present the stability criteria based on the exponential test functions framework. In both results, the stability test reduces to verifying the positive definiteness of an $n\times n$ matrix, which depends on a complex parameter $s,$ over a finite grid $\mathcal D_\delta\subset\C_{\Re>0},$ where the parameter $\delta$ is specified.
\begin{thm}
    \label{thm_mesh}
    Let Assumption~\textup{\ref{assump_1}} hold.
System~\textup{(\ref{sys_mult})} is exponentially stable, if and only if
    $$
\mathcal K (s)>0\quad \forall\, s\in\mathcal D_{\delta_1},
    $$
    where $\,\delta_1=\beta_0/K.$
\end{thm}
\textit{Proof.} \textit{Necessity} follows from Theorem~\ref{thm_preliminaries} and the expression~(\ref{func_value_exp}) for any $s\in\C$ with $\Re(s)>0.$ 

\textit{Sufficiency}. First of all, the condition of the theorem implies that
\begin{align*}
v_0(e^{s\cdot}\gamma) = \dfrac{1}{2\Re(s)} \gamma^* \mathcal K(s) \gamma >0 \quad \forall\, s\in\mathcal D_{\delta_1},\;\,\forall\, \gamma\in\Gamma_1.
\end{align*}
Assume, by contradiction,  that system~(\ref{sys_mult}) is unstable. By Theorem~\ref{thm_preliminaries}, in view of the comments given in Section~\ref{sec_motivation}, there exist $\tilde{s}\in\mathcal D$ and $\gamma\in \Gamma_1$ such that $v_0(e^{\tilde{s}\cdot}\gamma)\<-\beta_0\|\gamma\|^2 = -\beta_0.$ By the construction of $\mathcal D_{\delta_1},$ there exists $\tilde{s}_1\in \mathcal D_{\delta_1}$ such that $|\tilde{s}-\tilde{s}_1|\<\delta_1=\beta_0/K.$ By Theorem~\ref{thm_error}, we get that
  $$
  \Bigl|v_0(e^{\tilde{s}\cdot}\gamma) - v_0(e^{\tilde{s}_1\cdot}\gamma)\Bigr|\< K|\tilde{s}-\tilde{s}_1| \< \beta_0.
    $$
    It follows that
\begin{align*}
 v_0(e^{\tilde{s}_1\cdot}\gamma) \<  v_0(e^{\tilde{s}\cdot}\gamma) + \beta_0 \<0,\quad \tilde{s}_1\in \mathcal D_{\delta_1},
\end{align*}
a contradiction.
$\hfill\Box$

A modification similar to that in~\citep[][Theorem~8]{Mondie_review} leads to our next result. Similar ideas have also been exploited in~\citep{Belov_bachelor}.
\begin{thm}
\label{thm_mesh_2}
Let Assumption~\textup{\ref{assump_1}} hold.
System~\textup{(\ref{sys_mult})} is exponentially stable, if and only if
    $$
\mathcal K_1 (s)\eqd \dfrac{1}{2 \textup{Re}(s) }\mathcal K (s) - \alpha_0 I>0\quad \forall\, s\in\mathcal D_{\delta_2},
    $$
    where $\,\delta_2=(\alpha_0+\beta_0)/K.$
\end{thm}

\textit{Proof.} \textit{Necessity}. By Theorem~\ref{thm_preliminaries} and the expression~(\ref{func_value_exp}), we have
\begin{align*}
v_0(e^{s\cdot}\gamma) = \dfrac{1}{2\Re(s)} \gamma^* \mathcal K(s) \gamma > \alpha_0 \gamma^*\gamma\quad \!\forall\,\gamma\ne 0,
\end{align*}
which implies positive definiteness of $\mathcal K_1 (s)$ for any $s$ with $\Re(s)>0.$ 

\textit{Sufficiency}. The condition of the theorem implies that
\begin{align*}
v_0(e^{s\cdot}\gamma) = \dfrac{1}{2\Re(s)} \gamma^* \mathcal K(s) \gamma >\alpha_0 \quad \forall\, s\in\mathcal D_{\delta_2},\;\,\forall\, \gamma\in\Gamma_1.
\end{align*}
Similarly to the proof of Theorem~\ref{thm_mesh}, assuming that system~(\ref{sys_mult}) is unstable, we get that there exist $\tilde{s}\in\mathcal D,$  $\tilde{s}_1\in \mathcal D_{\delta_2}$ and $\gamma\in\Gamma_1$ such that
$$
v_0(e^{\tilde{s}\cdot}\gamma)\<-\beta_0,\quad |v_0(e^{\tilde{s}\cdot}\gamma) - v_0(e^{\tilde{s}_1\cdot}\gamma)|\<\alpha_0+\beta_0.
$$
Since $\tilde{s}_1\in \mathcal D_{\delta_2},$ we get the following chain of inequalities:
\begin{align*}
\alpha_0<\dfrac{1}{2\Re(\tilde{s}_1)} \gamma^* \mathcal K(\tilde{s}_1) \gamma &=v_0(e^{\tilde{s}_1\cdot}\gamma) \\ &\<v_0(e^{\tilde{s}\cdot}\gamma)+\alpha_0+\beta_0\<\alpha_0,
\end{align*}
a contradiction.
$\hfill\Box$

Compared to Theorem~\ref{thm_mesh}, Theorem~\ref{thm_mesh_2} provides us with a refined grid, with the expense that the stability condition is no longer expressed exclusively in terms of $\mathcal K(s).$ Interestingly, the matrix $\mathcal K(s)$ has a clear meaning in terms of the Laplace transform of the delay Lyapunov matrix as shown in the next section. Compared to the stability conditions in terms of the matrix~(\ref{matrix_U_block}) mentioned in the introduction, an advantage of Theorems~\ref{thm_mesh} and~\ref{thm_mesh_2} is that the dimension of the stability test does not grow when $\delta$ decreases. Instead, the complexity is reflected in a number of matrices whose positive definiteness is to be verified.


\section{Connection to the Laplace Transform and Further Discussion}

\subsection{Laplace transform of the delay Lyapunov matrix}

It turns out that the matrix $G(s)$ defined in~(\ref{matrix_G_s}) has a simple connection with the Laplace transform of the delay Lyapunov matrix. Indeed, define
\begin{equation}
\label{Laplace_transform_U_def}
\widehat{U}(s) = \int_0^{+\infty} e^{-st} U(t) \dd t,\quad  \Re(s)>\sigma_0,
\end{equation}
where a real constant $\sigma_0$ is chosen in such a way that $\widehat{U}$ is well-defined. Then,
applying the Laplace transform to the dynamic property~(\ref{eq_dynamic}) we get
\begin{align*}
s\widehat{U}(s) &- U(0) = \widehat{U}(s) A_0 + \sum_{k=1}^m \int_{-h_k}^{+\infty} U(\theta)e^{-s\theta}\dd\theta\\ &\times \Bigr(e^{-s h_k} A_k\Bigl)
\\&=\widehat{U}(s) A_0 + \sum_{k=1}^m \left(\widehat{U}(s) + \mathcal L_k^T(s) \right) \Bigr(e^{-s h_k} A_k\Bigl).
\end{align*}
Rearranging the terms, we obtain nothing else but
\begin{align}
G(s)&=\widehat{U}(s)\Lambda(s),\quad\text{and}\notag\\
\widehat{U}(s) &= G(s) \Lambda^{-1}(s),\quad \text{if}\quad s\notin \Sigma_{(1)}.\label{Laplace_transform_U}
\end{align}
Notice that formula~(\ref{Laplace_transform_U}) determines an analytic continuation of the integral~(\ref{Laplace_transform_U_def}) to $\mathbb{C}\setminus \Sigma_{(1)},$ since
the matrix $G(s)$ is defined in~(\ref{matrix_G_s}) for any $s\in\C$ as long as the Lyapunov condition holds.
Expression~(\ref{func_value_exp}) connects the value of the functional on an exponential test function with the Laplace transform $\widehat{U}$ as follows:
\begin{align*}
v_0&(e^{s\cdot}\gamma) =\dfrac{1}{2\Re(s)} \Bigl(\Lambda(s)\gamma\Bigr)^*\\ &\times\Bigl(\widehat{U}(s) + \widehat{U}^*(s) -\Lambda^{*-1}(s)W\Lambda^{-1}(s)\Bigr) \Bigl(\Lambda(s)\gamma\Bigr).
\end{align*}
Interestingly, the formula~(\ref{Laplace_transform_U}) for the Laplace transform can be inverted. 
Indeed, it is well-known that $\Lambda^{-1}(s)$ is the Laplace image of the fundamental matrix $K(t)$ of system~(\ref{sys_mult}), see \cite{Khar_book} for the definition.
    Let us introduce the function
    \begin{align*}
g(t)&=U(0)\delta(t) \\ &+ \sum_{k=1}^m\int_{-h_k}^0 U^T(\theta+h_k) \delta(t+\theta) \dd\theta A_k,\quad t\>0,
    \end{align*}
    where $\delta(t)$ is the Dirac delta distribution.
    It is easy to check that $G(s)$ is nothing else but the Laplace image of $g(t).$ Thus, by the convolution theorem we get from~\textup{(\ref{Laplace_transform_U})} that
    \begin{align}
\label{connection_U_K}
U(t) &= \int_0^t g(\xi)K(t-\xi)\dd\xi = U(0)K(t) \\ &+ \sum_{k=1}^m\int_{-h_k}^0 U^T(\theta+h_k) A_k K(t+\theta)\dd\theta,\quad t\>0.\notag
\end{align}
Formula~(\ref{connection_U_K}) represents a known connection 
between the delay Lyapunov matrix and the fundamental matrix, see \citep[][Lemma~4]{EgMond2014}.



\subsection{An interesting property}
The proof of the next theorem is given in Appendix~\ref{app_2}.
\begin{thm}
\label{thm_interest_property}
The matrix $G(s)$ satisfies the equation
\begin{equation}
\label{eq_matrix_algebraic_G}
\Lambda^T(s) G(-s) + G^T(s)\Lambda(-s) = W.
\end{equation}
\end{thm}

\begin{rem}
\label{rem_bilateral}
Theorem~\textup{\ref{thm_interest_property}} can be reformulated in terms of the Laplace transform as
\begin{align*}
  \widehat{U}(s) +  \widehat{U}^T(-s) = \left(\Lambda^{-1}(-s)\right)^T W\Lambda^{-1}(s),
\end{align*}
provided that both $s$ and $(-s)$ are not the eigenvalues of the system, and both $\widehat{U}(s)$ and $\widehat{U}(-s)$ are well-defined.
On the other hand, notice that
\begin{align*}
 \widehat{U}(s) +  \widehat{U}^T(-s) &= \int_0^{+\infty} e^{-st} U(t) \dd t + \int_0^{+\infty} e^{st} U^T(t) \dd t \\ &=\int_{-\infty}^{+\infty} e^{-st} U(t) \dd t,
\end{align*}
which is the bilateral Laplace transform of $U.$
As a particular case, we recover the Fourier transform employed in \cite{Khar_book}. We emphasize however that identity~\textup{(\ref{eq_matrix_algebraic_G})} holds for all $s\in\mathbb{C}$ whenever the Lyapunov condition holds, regardless of the domain of definition of the bilateral Laplace transform.
\end{rem}
\begin{cor}
If system~\textup{(\ref{sys_mult})} is exponentially stable then $U(t)\xrightarrow[t\to\pm\infty]{} \mathbb{O}.$ Moreover, there exists
$$
\int_{-\infty}^{+\infty} U(t)\dt = (\mathcal A^{-1})^T W \mathcal A^{-1},\quad \mathcal A=\Sum_{k=0}^m A_k.
$$
\end{cor}
\textit{Proof}. Convergence of $U(t)$ to zero follows from formula~(\ref{connection_U_K}), since the fundamental matrix $K(t)\xrightarrow[t\to+\infty]{} \mathbb{O}$ for exponentially stable systems. The integral expression is a particular case of Remark~\ref{rem_bilateral}  for $s=0.$ 
$\hfill\Box$
\begin{rem} The matrix $\mathcal A$ is invertible under Assumption~\textup{\ref{assump_1}}, since $\,0\notin\Sigma_{(1)}.$ Interestingly, the value of the above integral does not depend on the delays.
\end{rem}

\section{Computational issue}
In this section, we consider system~(\ref{sys_mult}) with commensurate delays, i.e.
\begin{equation}
\label{sys_commensurate}
\dot{x}(t)=\sum_{k=0}^m A_k x(t-k\mathfrak{h}),\quad t\>0.
\end{equation}

\subsection{Delay Lyapunov matrix}
\label{sec_LM_computation}
Here, we recall the semianalytic procedure for computation of the delay Lyapunov matrix of system~(\ref{sys_commensurate}) developed in \cite{GLKhar2004}, see also \cite{Aliseyko2019} for a more general class of distributed delay systems and Appendix~A in \cite{Aleksandrova_Belov_SCL}.
The key idea is that, for system~(\ref{sys_commensurate}), it is possible to rewrite Definition~\ref{def_Lyapunov_matrix} as an ODE boundary value problem
for the set of auxiliary matrices
$$
Y_j(\theta) = U(\theta+(j-1)\mh),\quad\theta\in[0,\mh],
$$
where $j=-(m-1),\ldots,m.$ Vectorizing this problem, one gets
\begin{align}
\label{ODE_LM}
&\zeta'(\theta) = L \zeta(\theta),\quad \theta\in[0,\mh],\\
& R \zeta(0)= \begin{pmatrix}
    0_{(2m-1)n^2}\\
    -w
\end{pmatrix},\quad w=\textup{vec}(W),\notag
\end{align}
where the vector $\zeta$ is composed of $\textup{vec}(Y_m),\ldots,$ $\textup{vec}(Y_{-(m-1)}),$ $L$ is a $2mn^2\times 2mn^2$ block matrix,
\begin{align*}
L &=
\begin{pmatrix}
L_0 &L_1 & \ldots & \ldots &  L_m & \mathbb{O} & \ldots & \mathbb{O}\\
\mathbb{O} & L_0 & L_1 &  \ldots & \ldots &  L_m & \ldots & \mathbb{O}\\
&  &\ddots & \ddots &  &  & \ddots& \\
\mathbb{O}& \ldots & \mathbb{O} & L_0 & L_1 &  \ldots & \ldots &  L_m \\
-\widehat{L}_m& -\widehat{L}_{m-1} & \ldots & \ldots&  -\widehat{L}_0 & \mathbb{O} & \ldots & \mathbb{O}\\
\mathbb{O} & -\widehat{L}_m & \ldots &  \ldots & \ldots &   -\widehat{L}_0 & \ldots & \mathbb{O}\\
&  &\ddots &  &  &  & \ddots& \\
\mathbb{O}& \ldots & \mathbb{O} & -\widehat{L}_m & \ldots &  \ldots & \ldots &  - \widehat{L}_0
\end{pmatrix}
\end{align*}
with $\,L_j = A_j^T \otimes I,$ $\,\widehat{L}_j = I \otimes A_j^T,$ $\,j=\overline{0,m},$ and the matrix $R$ comes from the boundary conditions which, in turn, are induced by the connection $Y_j(0)=Y_{j-1}(\mh)$ and the algebraic property~(\ref{eq_algebraic}), see \cite{GLKhar2004,Aleksandrova_Belov_SCL} for the explicit expression of $R.$ Solving~(\ref{ODE_LM}) and unvectorizing the problem, one gets the delay Lyapunov matrix. 
As shown in \cite{Aliseyko2019}, the condition $\det R\ne 0$ is equivalent to the Lyapunov condition. It is worthy of mention that, when the delays are non-commensurate and the equation is scalar, the only method allowing to compute the delay Lyapunov matrix with a given accuracy is available in \cite{EgAl2025}.

\subsection{Calculation of the terms $\mathcal L_k$}

In this section, we focus on the calculation of the terms $\mathcal L_k(s)$ for a commensurate delay system~(\ref{sys_commensurate}).
We start with defining the terms
\begin{align}
\label{X_k}
\mathcal X_k(s) &= \int_{(k-1)\mathfrak{h}}^{k\mh} e^{s(\theta-(k-1)\mh)} U(\theta)\dd\theta \\ &=  e^{-s(k-1)\mh}\left( \mathcal L_k(s) - \mathcal L_{k-1}(s)\right), \notag
\end{align}
where $k=-(m-1),\ldots,0,\ldots, m.$ Note that, for negative indices, these terms are given by
\begin{align}
\label{X_minus_k}
\mathcal X_{-k}(s) &= \int_{-(k+1)\mathfrak{h}}^{-k\mh} e^{s(\theta+(k+1)\mh)} U(\theta)\dd\theta \\ &=  e^{s(k+1)\mh} \int_{k\mh}^{(k+1)\mathfrak{h}} e^{-s\theta} U^T(\theta)\dd\theta. \notag
\end{align}
It is not difficult to show that the terms $\mathcal X_{k}(s)$ satisfy the following system of linear algebraic matrix equations:
\begin{align}
\label{eq_X_k_1}
\mathcal X_k(s)&(sI + A_0) + \sum_{j=1}^m \mathcal X_{k-j}(s) A_j \\ &= e^{s\mh} U(k\mh) - U((k-1)\mh),\quad k=\overline{1,m},\notag\\
(sI - &A_0^T) \mathcal X_k(s)-\sum_{j=1}^m A_j^T \mathcal X_{k+j}(s)\label{eq_X_k_2}\\ &= e^{s\mh} U(k\mh) - U((k-1)\mh),\quad k=\overline{-(m-1),0}.\notag
\end{align}
Here, the first group of equations is obtained by multiplying the dynamic property~(\ref{eq_dynamic}) with $e^{s\theta}$ and then integrating it from $(k-1)\mh$ to $k\mh$ for $k=\overline{1,m},$ whereas the second is obtained by multiplying the transposed dynamic property by $e^{-s\theta}$ and then integrating it from $k\mh$ to $(k+1)\mh$ for $k=\overline{0,m-1},$ taking into account formula~(\ref{X_minus_k}). After vectorization, one gets
\begin{align}
\label{sys_solve_X_s}
(s I + L)z(s)= \begin{pmatrix}
    e^{sh}u(m\mh)- u((m-1)\mh) \\
    \vdots \\
    e^{sh}u(-(m-1)\mh)- u(-m\mh)
\end{pmatrix},
\end{align}
where $u(\theta)=\textup{vec}(U(\theta))$ and the vector $z$ is composed of $\textup{vec}(\mathcal X_m),\ldots,\textup{vec}(\mathcal X_{-(m-1)}).$ Notably, the matrix $L$ here is precisely the matrix arising in the computation of the delay Lyapunov matrix, see Section~\ref{sec_LM_computation}.

\begin{rem}
    It is mentioned in \citep[][p.~128]{Khar_book} that the spectrum of the matrix $L$ exhibits the Hamiltonian symmetry, i.e., it is symmetric with respect to both the real and imaginary axes. Thus, the matrix $s I + L$ is singular, if and only if $s\in\sigma(L).$
\end{rem}

It follows that, if $s\notin\sigma(L)$ then the terms $\mathcal X_k(s)$ can be found by solving (\ref{sys_solve_X_s}), i.e.,  based exclusively on the knowledge of $U(k\mh)$ for $k=\overline{0,m},$ without actually performing the integration. The terms $\mathcal L_k(s)$ and the matrix $G(s)$ can be then calculated as
\begin{align*}
\mathcal L_k(s) &= \Sum_{j=0}^{k-1} e^{s j \mh}\mathcal X_{j+1}(s),\quad k=\overline{1,m}, \\
G(s) &= U(0) + \Sum_{j=0}^{m-1}\mathcal X_{j+1}^T(s) \Sum_{l=1}^{m-j} A_{l+j} e^{-s l \mh}.
\end{align*}

\begin{rem}
Despite the fact that system~\textup{(\ref{sys_solve_X_s})} is not uniquely solvable in the resonant case, i.e.
when $s\in\sigma(L),$ the terms $\mathcal L_k(s)$ are still well-defined as long as the Lyapunov condition holds.
In fact, their computation is reduced to the computation of
$$
\int_0^{k\mh} e^{(sI+L)\theta}\dd\theta = \Sum_{l=1}^{+\infty} \dfrac{(sI+L)^{l-1}(k\mh)^l}{l!},
$$
which is an entire function regardless of whether the matrix $sI+L$ is singular. An elegant way for the computation of this integral is provided by the equality \citep{Aliseyko2019}
$$
\textup{exp}\begin{pmatrix}
    \mathbb{O} & I \\
    \mathbb{O} & sI+L
\end{pmatrix}k\mh = \begin{pmatrix}
 I & \int_0^{k\mh} e^{(sI+L)\theta}\dd\theta \\
 \mathbb{O} & e^{L k \mh}
\end{pmatrix}.
$$

\end{rem}

\subsection{Single delay case}

In the single delay case, i.e. when $m=1,$ the set of equations~(\ref{eq_X_k_1})--(\ref{eq_X_k_2}) is reduced to
\begin{align*}
    \mathcal X_1(s)(sI + A_0) + \mathcal X_{0}(s) A_1 &= e^{sH} U(H) - U(0),\\
    (sI - A_0^T) \mathcal X_0(s)- A_1^T \mathcal X_{1}(s) &= e^{s H} U(0) - U^T(H),
\end{align*}
where $\mathcal X_1=\mathcal L_1$ is the only term required to compute~$G.$ Eliminating $\mathcal X_{0}$ from the above system, we arrive at the equation
\begin{align*}
&(sI - A_0^T)\mathcal L_1(s)(sI + A_0) + A_1^T \mathcal L_{1}(s) A_1  = (sI - A_0^T)\\ &\times (e^{sH} U(H) - U(0))  - (e^{s H} U(0) - U^T(H)) A_1.
\end{align*}
Transforming the right-hand side of the above equation using the algebraic property~(\ref{eq_algebraic}), we arrive at the following result.
\begin{prop}
\label{prop_computation_L_1}
The term $\mathcal L_1$ solves the following algebraic matrix equation:
\begin{align*}
(sI - A_0^T)&\mathcal L_1(s)(sI + A_0) + A_1^T \mathcal L_{1}(s) A_1 \\ & = e^{s H}\Lambda^T(s) U(H) + U(0) \Lambda(-s) - W.\notag
\end{align*}
\end{prop}
\begin{cor}If $\det\, M(s)\ne 0,$ where
$$
M(s) = (sI + A_0^T)\otimes (sI - A_0^T) + A_1^T\otimes A_1^T,
$$
then the term $\mathcal L_1$ can be computed as
\begin{align*}
\mathcal L_1(s) = \textup{vec}^{-1}\Bigl[M^{-1}(s)\textup{vec}(e^{s H}&\Lambda^T(s) U(H)\\ &+ U(0) \Lambda(-s) - W)\Bigr].
\end{align*}
\end{cor}
\begin{rem}
    It is not difficult to check that the condition $\det (sI+L)=0$ implies $\det M(s)=0.$
\end{rem}

\subsection{Implementation remarks}
\label{sec_implementation}
In the numerical examples below, the finite set $\mathcal D_\delta$ with the property~(\ref{grid_property}) is defined as follows:
\begin{align*}
\mathcal D_\delta &= \Bigl\{s\;\Bigl|\; \Re(s) = \left(j-\dfrac12 \right)\dfrac{\hat{\alpha}}{N_1}, \; \Im(s) = \left(k-\dfrac12 \right)\dfrac{\hat{\beta}}{N_2},\\ j&=\overline{1,N_1},\, k=\overline{1,N_2} \Bigr\},\;\, N_1=\left\lceil\dfrac{\hat{\alpha}}{\delta\sqrt{2}}\right\rceil,\;\, N_2=\left\lceil\dfrac{\hat{\beta}}{\delta\sqrt{2}}\right\rceil.
\end{align*}
Next, the constant $\hat{\alpha}$ is computed using the algorithm presented in \cite{Gomez2019} which is based on \cite{TH1996}, and
$
\hat{\beta} = \mu(-i A_0) + \sum_{j=1}^m \|A_j\|,
$
where $\mu$ is the matrix measure \citep{MK1989}.
Next, the constants in Theorem~\ref{thm_preliminaries} are defined as follows  \citep{My_Automatica_neutral}:
\begin{align*}
\beta_0=\dfrac{1}{2\hat{\alpha}},\quad \alpha_0=\dfrac{\lambda_{\textup{min}}(W)\varkappa}{4},\quad \varkappa=\min\{\varkappa^*,h\},
\end{align*}
where $\varkappa^*$ is a root of the equation
$$
\|A_1\|+\|A_0\|(1+\|A_1\|h)e^{\|A_0\|\varkappa^*}=\dfrac{1}{2\varkappa^*}.
$$
Note that the choice of $\beta_0$ is justified by Corollary~\ref{cor_func_on_sol}.

\section{Numerical Examples}
In this section, we illustrate the results of Section~\ref{sec_stability_test} on the following test systems:
\begin{align}
\label{Ex2_discr}
\dot{x}(t) &= 
\begin{pmatrix}
    0 & 1 \\
    -1 & -2
\end{pmatrix}x(t) + 
\begin{pmatrix}
    0 & 0 \\
    -1 & 0.5
\end{pmatrix} x(t-h),\\
\label{Ex3_A0_zero}
\dot{x}(t) &= 
\begin{pmatrix}
    -1 & 0.5 \\
    0 & a
\end{pmatrix} x(t-h),
\end{align}
and compare them with the stability criteria presented in \citep{Gomez2019,Mondie_review,Discr2025,Aleksandrova_Belov_SCL}, which are all given in terms of the matrix~(\ref{matrix_U_block}).
%
%
The results of numerical experiments are summarized in Tables~\ref{Table_1} and \ref{Table_2}. There, 
dim. refers to the dimension of the matrix $\mathcal{K}_N$ for the sufficient stability test: ``dim. FM'' to the result of \cite{Gomez2019}, ``dim. FM refined'' to Theorem~8 in \cite{Mondie_review}, ``dim. Discr'' to the result of \cite{Discr2025} in Table~\ref{Table_1} and to the one of \cite{Aleksandrova_Belov_SCL} in Table~\ref{Table_2}; ``\# Matr.'' refers to a number of $2\times 2$ matrices required to verify Theorem~\ref{thm_mesh} or \ref{thm_mesh_2}. We conclude that our results work very well for small delay values and are very sensitive to increasing the delay, as well as in the vicinity of stability boundaries. We emphasize however that, even when the obtained number of matrices is huge, Theorems~\ref{thm_mesh} and \ref{thm_mesh_2} still can be verified, while testing the positive definiteness of huge matrices is subject to computational limitations for high dimensions.

\begin{table}[H]
\begin{center}
\caption{Number of nodes in the grid $\mathcal D_{\delta_1}$, Theorem~\ref{thm_mesh} (\# Matr.) for system~(\ref{Ex2_discr}) with different $h$}\label{Table_1}
\begin{tabular}{|c|c||c|c|}
\hline
$h$ & \# Matr.  & dim. FM & dim. Discr\\
\hline
0.3 & 1 & 22 & 4 \\
\hline
0.4 & 1 & 44 & 4 \\
\hline
0.5 & 1 & 82 & 4 \\ 
\hline
0.6 & 1 & 152 & 4 \\
\hline
1.5 & 9 & 11588 & 4 \\ 
\hline
10 & 72446 & $-$ & 18 \\
\hline
\end{tabular}
\end{center}
\end{table}
\begin{table*}[ht]
\centering
\caption{Number of nodes in the grids $\mathcal D_{\delta_1}$ (Th.~\ref{thm_mesh}) and $\mathcal D_{\delta_2}$ (Th.~\ref{thm_mesh_2}) (\# Matr.) for system~(\ref{Ex3_A0_zero})}\label{Table_2}
\label{table_1}
\vspace{2mm}
\begin{small}
\begin{tabular}{|c|c|c||c|c|c|c|}
\hline
$(a,h)$ & \# Matr. $\mathcal D_{\delta_1}$ & \# Matr. $\mathcal D_{\delta_2}$ & dim. FM & dim. FM ref.  & dim. Discr & Result\\
\hline
$(-1.25,0.5)$ & $2$ & $1$ & $178$ & $28$ & $4$ &  exp. st\\
\hline
$(-1.25,0.75)$ & $15$ & $12$ & $790$ & $88$ & $14$ &  exp. st\\
\hline
$(1.25,0.5)$ & $1$ & $1$ & $158$ & $24$ & $4$ &  unst.\\
\hline
$(1.25,1.25)$ & $312$ & $264$ & $6832$ & $502$ & $60$ &  unst.\\
\hline
\end{tabular}
\end{small}
\end{table*}
\section{Conclusion}
In this work, we propose an exponential test functions framework for verifying the positivity of Lyapunov--Krasovskii functionals with prescribed derivatives. This framework allows us to develop new finite-dimensional stability tests in terms of delay Lyapunov matrices, as well as reveals an interesting connection between the value of the functional on an exponential test function and the Laplace transform of the delay Lyapunov matrix. Some interesting new properties of the 
delay Lyapunov matrix are discovered as well.

\section*{Acknowledgments}

The author is deeply grateful to all colleagues with whom she discussed various aspects of this work, especially Prof. Vladimir L. Kharitonov for valuable discussions, as well as Tessina Scholl, Prof. Alexey Egorov, Prof. Alexey P. Zhabko and Prof. Juan J.L Velázquez. She would also like to acknowledge the contribution of her former student Aleksandr Belov, whose bachelor thesis provided the starting point for this work \citep{Belov_bachelor}. 

\appendix
\section{Proof of Theorem~\ref{thm_value_bilinear}}
\label{app_1}

A direct substitution of the exponential test functions in the bilinear functional~(\ref{func_bilinear}) yields
\begin{align}
\label{func_proof_1}
V(e^{s_1\cdot}\gamma_1,e^{s_2\cdot}\gamma_2) &= \gamma_1^* \Biggl( U(0) +  F(s_2)+ F^T(\bar{s}_1)\\ &+ \sum_{j=1}^m\sum_{k=1}^m A_j^T \mathcal{R}_{jk} A_k
\Biggr) \gamma_2,\notag
\end{align}
where $F(s) = \Sum_{k=1}^m \mathcal{L}_k^T(s)\Bigl( A_k e^{-s h_k}\Bigr),$
\begin{align*}
\mathcal{R}_{jk} &= \int_{-h_j}^0\int_{-h_k}^0 e^{\bar{s}_1 \theta_1} e^{s_2 \theta_2}  U(\theta_1+h_j-\theta_2-h_k) d\theta_2 d\theta_1.
\end{align*}
\textit{Part~1. Calculation of $\mathcal{R}_{jk}.$} It is easy to see that
\begin{gather*}
\mathcal{R}_{jk}= e^{-\bar{s}_1 h_j} e^{-s_2 h_k}\!\int_0^{h_j}\!\!\int_0^{h_k}\! e^{\bar{s}_1 \theta_1} e^{s_2 \theta_2}  U(\theta_1-\theta_2) d\theta_2 d\theta_1
\\=e^{-\bar{s}_1 h_j} e^{-s_2 h_k}
\int_0^{h_j} e^{(\bar{s}_1 + s_2)\theta_1} \int_{\theta_1-h_k}^{\theta_1} e^{-s_2\theta} U(\theta) \dd \theta \dd\theta_1.
\end{gather*}
Now, partial integration yields
\begin{align*}
\mathcal{R}_{jk}
&=\dfrac{e^{-\bar{s}_1 h_j} e^{-s_2 h_k}}{\bar{s}_1 + s_2} \Biggl(e^{(\bar{s}_1 + s_2) h_j} \int_{h_j-h_k}^{h_j} e^{-s_2\theta} U(\theta) \dd \theta \\ &- \int_{-h_k}^{0} e^{-s_2\theta} U(\theta) \dd \theta - \int_0^{h_j} e^{\bar{s}_1\theta_1} U(\theta_1) \dd \theta_1 \\&+ e^{s_2 h_k}\int_0^{h_j} e^{\bar{s}_1\theta_1} U(\theta_1-h_k) \dd \theta_1  \Biggr).
\end{align*}
Taking into account the fact that
$$
\int_{h_j-h_k}^{h_j} \!\!e^{-s_2\theta} U(\theta) \dd \theta = e^{-s_2 h_j}\!\int_{0}^{h_k}\! e^{s_2\theta_1} U^T(\theta_1-h_j) \dd \theta_1,
$$
we conclude that 
\begin{align*}
\mathcal{R}_{jk} &= \dfrac{1}{\bar{s}_1 + s_2} \Bigl(e^{-s_2 h_k}\mathcal{F}_{kj}^T(s_2) + e^{-\bar{s}_1 h_j}\mathcal{F}_{jk}(\bar{s}_1)\\ &- e^{-\bar{s}_1 h_j} e^{-s_2 h_k} \mathcal L_k^T (s_2) -  e^{-\bar{s}_1 h_j}e^{-s_2 h_k} \mathcal{L}_j(\bar{s}_1)\Bigr).
\end{align*}

\textit{Part~2. The value of the bilinear functional.} Substituting the obtain expression back in~(\ref{func_proof_1}), we conclude that the functional $V(\ph_{s_1},\ph_{s_2})$ is of the form~(\ref{value_bilinear_func})
with the matrix
\begin{align*}
\mathcal Q &(s_1,s_2) = (\bar{s}_1 + s_2) U(0) \\ &+  \left((\bar{s}_1 + s_2)I - \sum_{j=1}^m  e^{-\bar{s}_1 h_j} A_j^T\right) F(s_2) \\ &+ F^T(\bar{s}_1) \left((\bar{s}_1 + s_2)I - \sum_{k=1}^m e^{-s_2 h_k}  A_k \right) + \Psi \\
&=(\bar{s}_1 + s_2) U(0) + \Lambda^T(\bar{s}_1)F(s_2)+F^T(\bar{s}_1)\Lambda(s_2)\\
&+\bigl(s_2 I + A_0^T \bigr) F(s_2)
+F^T(\bar{s}_1)\bigl(\bar{s}_1 I + A_0\bigr)+ \Psi,
\end{align*}
where
\begin{align*}
\Psi&= \sum_{k=1}^m \left(\sum_{j=1}^m A_j^T \mathcal{F}_{kj}^T(s_2)\right) A_k e^{-s_2 h_k} \\
&+ \sum_{j=1}^m e^{-\bar{s}_1 h_j} A_j^T \left(\sum_{k=1}^m \mathcal{F}_{jk}(\bar{s}_1) A_k\right).
\end{align*}
It remains to use the property~(\ref{aux_relation_integrals})
to transform the term $\Psi.$ After simple algebraic manipulations, taking into account the algebraic property~(\ref{eq_algebraic}) of the delay Lyapunov matrix, we arrive at the desired expression for the matrix $Q,$ where $G(s)=U(0)+F(s).$ $\hfill\Box$

\section{Proof of Theorem~\ref{thm_interest_property}}
\label{app_2}
Consider first the equations~(\ref{aux_relation_integrals}). Multiplying each of them on the right by $e^{-s h_k} A_k^T$ and summing over $k,$ we get
\begin{align*}
\Sum_{j=1}^m&\Sum_{k=1}^m e^{-s h_k} A_k^T \mathcal{F}_{kj}(s) A_j + F^T(s)(s I + A_0) \\ &= \Sum_{k=1}^m A_k^T U(h_k) -  \left(\Sum_{k=1}^m e^{-s h_k} A_k^T\right) U(0)
\end{align*}\begin{align*} &=\Sum_{k=0}^m A_k^T U(h_k) + \Lambda^T(s) U(0) - s\, U(0),
\end{align*}
where $F(s) = \Sum_{k=1}^m \mathcal{L}_k^T(s)\Bigl( A_k e^{-s h_k}\Bigr) = G(s) - U(0).$
Now,
transpose and replace $s$ with $-s:$
\begin{align*}
\Sum_{j=1}^m&\Sum_{k=1}^m e^{s h_j} A_k^T \mathcal{F}_{jk}^T(-s) A_j + (A_0^T-s I)F(-s)
\\ &=\Sum_{k=0}^m U^T(h_k)A_k  + U(0)\Lambda(-s)  + s\, U(0).
\end{align*}
Summing both equations, we arrive at
\begin{align*}
\Sum_{k=1}^m &\sum_{j=1}^m A_k^T \Bigl(e^{-s h_k}\mathcal{F}_{kj}(s) + e^{s h_j}\mathcal{F}_{jk}^T(-s)\Bigr) A_j  \\
&+ (A_0^T-s I)F(-s)+ F^T(s)(s I + A_0)
\\
&= -W  + \Lambda^T(s)U(0) + U(0) \Lambda(-s).
\end{align*}
Observe that
\begin{align*}
&e^{-s h_k}\mathcal{F}_{kj}(s) = e^{s(h_j- h_k)}\int_{-h_j}^{h_k-h_j} e^{s\theta}U(\theta)\dd\theta \\ &= e^{s(h_j- h_k)}\left[\int_{0}^{h_k-h_j} e^{s\theta}U(\theta)\dd\theta+\mathcal L_j^T(-s) \right].
\end{align*}
Hence,
\begin{align*}
e^{-s h_k}\mathcal{F}_{kj}(s)&+e^{s h_j}\mathcal{F}_{jk}^T(-s) \\ &=  e^{s (h_j-h_k)} \Bigl(\mathcal{L}_k(s)+\mathcal{L}_j^T(-s) \Bigr).
\end{align*}
Substituting this back in the preceding equation, we finally obtain
\begin{align*}
& \left(A_0^T-s I+\Sum_{k=1}^m e^{-s h_k} A_k^T\right)F(-s) \\ &+F^T(s) \left(s I+A_0+\Sum_{j=1}^m e^{s h_j} A_j\right) \\
&= -W  + \Lambda^T(s)U(0) + U(0) \Lambda(-s),
\end{align*}
which proves the desired matrix equation. $\hfill\Box$

\end{document}